\documentclass[a4paper,english]{scrartcl}
\usepackage[utf8x]{inputenc}
\usepackage[T1]{fontenc}
\usepackage{babel}
\usepackage{amsmath,amssymb}
\usepackage[amsmath,thref,thmmarks]{ntheorem}
\usepackage[pdftex]{graphicx}
\usepackage{color}
\usepackage{url}
\usepackage[all]{xy}

\theoremstyle{plain}
\theoremheaderfont{\normalfont\bfseries}
\theorembodyfont{\itshape}
\theoremseparator{:}
\theoremnumbering{arabic}
\theoremsymbol{}

\newtheorem{thm}{Theorem}[section]

\theoremstyle{plain}
\theoremheaderfont{\normalfont\bfseries}
\theorembodyfont{\itshape}
\theoremseparator{:}
\theoremnumbering{arabic}
\theoremsymbol{}

\newtheorem{proposition}[thm]{Proposition}

\theoremstyle{plain}
\theoremheaderfont{\normalfont\bfseries}
\theorembodyfont{\itshape}
\theoremseparator{:}
\theoremnumbering{arabic}
\theoremsymbol{}

\theoremstyle{plain}
\theoremheaderfont{\normalfont\bfseries}
\theorembodyfont{\itshape}
\theoremseparator{:}
\theoremnumbering{arabic}
\theoremsymbol{}

\newtheorem{lemma}[thm]{Lemma}

\theoremstyle{plain}
\theoremheaderfont{\normalfont\bfseries}
\theorembodyfont{\itshape}
\theoremseparator{:}
\theoremnumbering{arabic}
\theoremsymbol{}

\theoremstyle{plain}
\theoremheaderfont{\normalfont\bfseries}
\theorembodyfont{\itshape}
\theoremseparator{:}
\theoremnumbering{Alph}
\theoremsymbol{}

\theoremstyle{plain}
\theoremheaderfont{\normalfont\bfseries}
\theorembodyfont{\itshape}
\theoremseparator{:}
\theoremnumbering{Alph}
\theoremsymbol{}

\theoremstyle{plain}
\theoremheaderfont{\bfseries}
\theorembodyfont{\normalfont}
\theoremseparator{:}
\theoremnumbering{arabic}
\theoremsymbol{}

\newtheorem{definition}[thm]{Definition}

\theoremstyle{plain}
\theoremheaderfont{\bfseries}
\theorembodyfont{\normalfont}
\theoremseparator{:}
\theoremnumbering{arabic}
\theoremsymbol{}

\theoremstyle{plain}
\theoremheaderfont{\bfseries}
\theorembodyfont{\normalfont}
\theoremseparator{:}
\theoremnumbering{arabic}
\theoremsymbol{}

\newtheorem{bemmn}[thm]{Remark}

\theoremstyle{plain}
\theoremheaderfont{\bfseries}
\theorembodyfont{\normalfont}
\theoremseparator{:}
\theoremnumbering{arabic}
\theoremsymbol{}

\newtheorem{notatmn}[thm]{Notation}

\theoremstyle{nonumberplain}
\theoremheaderfont{\bfseries}
\theorembodyfont{\normalfont}
\theoremseparator{:}
\theoremnumbering{arabic}
\theoremsymbol{}

\newtheorem{bemon}{Remark}

\theoremstyle{nonumberplain}
\theoremheaderfont{\bfseries}
\theorembodyfont{\normalfont}
\theoremseparator{:}
\theoremnumbering{arabic}
\theoremsymbol{}

\theoremstyle{nonumberplain}
\theoremheaderfont{\bfseries}
\theorembodyfont{\normalfont}
\theoremseparator{:}
\theoremnumbering{arabic}
\theoremsymbol{}

\newtheorem{notat}{Notation}

\theoremstyle{plain}
\theoremheaderfont{\normalfont\scshape}
\theorembodyfont{\itshape}
\theoremseparator{:}
\theoremnumbering{arabic}
\theoremsymbol{}

\theoremstyle{plain}
\theoremheaderfont{\normalfont\scshape}
\theorembodyfont{\itshape}
\theoremseparator{:}
\theoremnumbering{arabic}
\theoremsymbol{}

\theoremstyle{nonumberplain}
\theoremheaderfont{\normalfont\scshape}
\theorembodyfont{\itshape}
\theoremseparator{:}
\theoremnumbering{arabic}
\theoremsymbol{}

\theoremstyle{nonumberplain}
\theoremseparator{:}
\theoremheaderfont{\scshape}
\theorembodyfont{\upshape}
\theoremsymbol{{\Large\ensuremath{_\dashv}}}

\newtheorem{beweis}{Proof}

\theoremstyle{nonumberplain}
\theoremseparator{:}
\theoremheaderfont{\scshape}
\theorembodyfont{\upshape}
\theoremsymbol{\ensuremath{\square}}

\newcommand{\<}{\langle}
\renewcommand{\>}{\rangle}
\renewcommand{\phi}{\varphi}
\newcommand{\Gdw}{\Leftrightarrow}

\newcommand{\op}[1]{\operatorname{#1}}
\newcommand{\Pot}{\op{\mathcal{P}}}

\newcommand{\ZFC}{\op{ZFC}}

\newcommand{\HOD}{\op{HOD}}

\newcommand{\PCF}{\op{PCF}}

\newcommand{\union}{\bigcup\limits}

\newcommand{\restr}{\upharpoonright}
\newcommand{\concat}{{}^\smallfrown}

\newcommand{\dom}{\op{dom}}
\newcommand{\degree}{\op{deg}}

\newcommand{\otp}{\op{otp}}

\newcommand{\ult}{\op{Ult}}
\newcommand{\On}{\op{On}}

\newcommand{\crit}{\op{crit}}
\newcommand{\ran}{\op{ran}}

\newcommand{\col}{\op{Col}}

\newcommand{\cof}{\op{cof}}

\newcommand{\hull}{\op{Hull}}
\newcommand{\Th}{\op{Th}}
\newcommand{\goedel}[1]{\ulcorner #1 \urcorner}

\newcommand{\prestack}{\op{\mathcal{R}}}

\newcommand{\fnktsraum}[2]{{}^{#1}{}_{#2}}

\newcommand{\ptwimg}[2]{{#1}"\left[{#2}\right]}
\newcommand{\kleiner}{\mathord{<}}
\newcommand{\kleinergleich}{\mathord{\leq}}

\newcommand{\groessergleich}{\mathord{\geq}}

\newcommand{\Hull}{\op{Hull}}

\newcommand{\finsubsets}[1]{{\left[#1\right]}^{\kleiner\omega}}

\newcommand{\tuples}[1]{{#1}^{\mathord{<}\omega}}
\newcommand{\eextend}{\trianglelefteq}

\newcommand{\length}{\op{lh}}

\begin{document}

\title{Canonical powersets for canonical models}
\author{Dominik Adolf\\
	Harbin Institute of Technology}
\maketitle

\begin{abstract}
 We show that the stack over a premouse whose height has uncountable cofinality is uniquely defined. We will also include an argument showing that this is the best possible result at this level of generality. 
\end{abstract}

\section{Introduction}

Beginning with Gödel's introduction of the constructible universe $L$, Set Theorists have studied a wide variety of canonical inner models of Set Theory. Nowadays such models are generally referred to as premice, though there exists a slew of different variants.

A premouse $\mathcal{M}$ is constructed relative to a predicate sequence $\vec{E}_\mathcal{M} = \<E^\mathcal{M}_\alpha: \alpha < (\On \cap \mathcal{M})\>$ where $E^\mathcal{M}_\alpha \subseteq \finsubsets{\alpha}$; if $\mathcal{M}$ is set sized, there might also be a top predicate $F^\mathcal{M}$. They admit a fine structural analysis as pioneered by Jensen, \cite{HSTRalfMartin}.

For a set sized premouse $\mathcal{M}$ and a natural number $n$, we consider the $n$-th projectum $\rho_n(\mathcal{M})$ the least ordinal $\rho \leq (\On \cap \mathcal{M})$ such that a new subset of $\alpha$ is suitably, dependent on $n$, definable (over the structure $(|\mathcal{M}|;\in,\vec{E},F^\mathcal{M})$). If $\kappa$ is a cardinal of $\mathcal{M}$, then every unbounded subset of $\kappa$ is definable over some level of the premouse some projectum of which equals $\kappa$. These levels are cofinal in $\kappa^+$ as computed in $\mathcal{M}$ if it exists. Conversely, every such level is encoded into some subset of $\kappa$ that is an element of $\mathcal{M}$.

\cite{stackmice} introduces the stack over premice $\mathcal{M}$ whose height is a regular cardinal $\kappa$ as the union of all premice that extend $\mathcal{M}$, are sound, project to $\kappa$, and are countably iterable. (Iterability is the higher order property that similar to wellfoundedness for Peano Arithmetic is the dividing line separating standard models from nonstandard ones.) By the above, the stack can be considered a canonical powerset operation for $\mathcal{M}$.

To save precious ink, we will make the following definition:

\begin{definition}
	Let $\mathcal{M}$ be a \emph{passive} premouse and let $\kappa := \On \cap \mathcal{M}$. $\prestack(\mathcal{M})$ is the set of premice $\mathcal{N}$ with the following properties
		\begin{itemize}
			\item $\mathcal{M} \eextend \mathcal{N}$,
			\item $\mathcal{N}$ is $n$-sound for $n < \omega$ minimal with $\rho_n(\mathcal{M}) = \kappa$
			\item $\mathcal{N}$ is weakly iterable.
		\end{itemize} 
\end{definition}

Unfortunately, in general, a premouse $\mathcal{M}$ of some arbitrary height $\kappa$ can fail to have a unique stack, meaning that there exist two premice $\mathcal{M}_l,\mathcal{M}_r$ in $\prestack(\mathcal{M})$ but neither is $\mathcal{M}_l$ an initial segment of $\mathcal{M}_r$ nor is $\mathcal{M}_r$ an initial segment of $\mathcal{M}_l$. 

Note that we cannot have a canonical powerset without direct comparability as by work of Schlutzenberg \cite{Farmerinternalstack} a mouse is uniformly definable from its restriction to its first uncountable cardinal.

In \cite{stackmice}, it is shown that comparability holds if $\kappa$ is an (uncountable) regular cardinal. Why this may seem of limited use, it was a key ingredient in developing the theory of the Core Model below one Woodin cardinal, \cite{knombl}. We improve on this by showing that uncountable cofinality is sufficient.

\begin{thm}\label{maintheorem}
	Let $\mathcal{M}$ be a passive premouse. Assume that $\cof(\kappa) > \omega$ where $\kappa := \On \cap \mathcal{M}$, then for any two premice $\mathcal{M}_l,\mathcal{M}_r$ from $\prestack(\mathcal{M})$ we have $\mathcal{M}_l \eextend \mathcal{M}_r$ or $\mathcal{M}_r \eextend \mathcal{M}_l$.
\end{thm}

\begin{bemmn}
	Note that our proof only requires basic properties common to most fine structural inner models like solidity of the standard parameter and condensation. That means that the theorem should easily generalize to hybrid- and $\HOD$-premice as long as they obey the usual rules. We have yet to check to what degree this extends to long extender fine structure, e.g. \cite{FarmerLongExtenders}.
\end{bemmn}

This result cannot be meaningfully improved - at least without making use of some covering properties of $\mathcal{M}$ - as premice with height of countable cofinality can fail to have unique stacks as we will demonstrate later in the paper. (The argument for this was relayed to us by Ralf Schindler, but we are unsure of its precise origin.)

We believe this result could be a first step towards sharpening our understanding of Core Model theory and removing some of the lingering assumptions about the behavior of the continuum function.

This paper will be divided into four parts including this introduction. The next part will give a short overview of the relatively modest ammount of Inner Model Theory - a rarity in this field - required for our main result. The third part will provide an example of premouse which fails to have a unique stack. The fourth part will be dedicated to the proof of the main theorem. 

\section{Preliminaries}

For this paper we shall fix a recursive enumeration $\<\ldots\>:\tuples{\On} \rightarrow \On$, i.e. $\<\vec{\alpha}\>$ is the unique ordinal such that 
\[\phi(f(\vec{\alpha}),\vec{\alpha},\<\ldots\> \restr \{\vec{\beta} \in \tuples{\On} : \<\vec{\beta}\> < \<\vec{\alpha\>}\})\]
holds for some fixed $\Delta_0$-formula $\phi$.

We will write ``$A$ codes $B$'' where $A \subset \On$ and $B \subset \tuples{\On}$ if and only if $\vec{\beta} \in B \Gdw \<\vec{\beta}\> \in A$. Furthermore, we will say some set of ordinals $A$ codes the ordinal $\gamma$ if and only if $\{(\alpha,\beta) \in \On^2 \vert \<\alpha,\beta\> \in A\}$ is a well-order of length $\gamma$.

Where convenient, we will identify finite sets of ordinals with their decreasing enumeration.

\subsection{Fine Structure}

We will use a reduct centric fine structure as in \cite{HSTRalfMartin}. Given an amenable $n$-sound $\mathcal{J}$-structure $M$, $\rho_{n + 1}(M)$ will denote the $(n + 1)$-st projectum and $p^M_{n + 1}$ will denote the $(n + 1)$-st standard parameter, which is standard.

A $\Sigma^{(n)}_1$-formula is one that can be reduced to a $\Sigma_1$-formula over the $n$-th reduct $M^n := (H^M_{\rho_n(M)};\in, \Th^M_n(\rho_n(M);p^M_n))$;

\[ \Th^M_{n + 1}(\alpha;q) := \{ (\goedel{\phi},\vec{\beta}) \vert \phi \text{ is } \Sigma^{(n)}_1, \vec{\beta} \in \tuples{\alpha}, M \models \phi(\vec{\beta},q) \} \]

for $\alpha, \ran(q) \subseteq \rho_n(M)$; $\Hull^M_{n + 1}(A)$ for $A \subset M^n$ is the set of $y \in M$ that for some $x \in A$ some code of $y$ is least in the order of construction (of $M^n$) witnessing some $\Sigma_1$ property holding of $x$ in $M^n$ - it is therefore the smallest $\Sigma^{(n)}_1$-elementary substructure of $M$ containing $A$.

We say $M$ is $(n + 1)$-sound above $\alpha$ if and only if $M = \Hull^M_{n + 1}(\alpha \cup \{p^M_{n + 1}\})$. As usual, $M$ is simply called $(n + 1)$-sound if and only if it is $(n + 1)$-sound above $\rho_{n + 1}(M)$. A generalized $(n + 1)$-solidity witness for $q \in \finsubsets{\rho_n(M)}$ is a tuple $((W_i,r_i) : i < \length(q))$ such that
\begin{itemize}
	\item $W_i$ is a transitive $n$-sound $\mathcal{J}$-structure,
	\item $r_i \in W_i$ is a finite set of ordinals of length $i$,
\end{itemize} and for all $i < \length(q)$, all $q^* \in \finsubsets{q(i)}$, and $\Sigma^{(n)}_1$-formula $\phi$
\[ M \models \phi(q \restr i, q^*) \Rightarrow W_i \models \phi(r_i, q^*). \]
Note that being a generalized witness is expressible as a $\Pi^{(n)}_1$-sentence.

\subsection{Premice}

Given a premouse $\mathcal{M} = (\mathcal{J}^{\vec{E}}_\alpha; \in, \vec{E}, F)$ and $\beta \leq \alpha$ we let $\mathcal{M} \vert \beta := (\mathcal{J}^{\vec{E}}_\beta; \in, \vec{E} \restr \beta, \emptyset)$ and $\mathcal{M} \vert\vert \beta := (\mathcal{J}^{\vec{E}}_\beta; \in, \vec{E} \restr \beta, (\vec{E} \cup \{(\alpha,F)\})(\beta))$. We say $\mathcal{M} \vert\vert \beta$ (but generally not $\mathcal{M} \vert \beta$) is an initial segment of $\mathcal{M}$, notated as $\mathcal{M} \vert\vert \beta \eextend \mathcal{M}$.

Our premice will be $\lambda$-indexed, though we are confident that our results should hold for other reasonable index schemes with minor adjustments. For a premouse $\mathcal{M}$, we let $\vec{E}_\mathcal{M} = (E^\mathcal{M}_\beta : \beta < \On \cap \mathcal{M})$ and $F^\mathcal{M}$ be the top predicate. If $\mathcal{M}$ is active, i.e. $F^\mathcal{M} \neq \emptyset$ then $F^\mathcal{M}$ is a map from $\Pot^\mathcal{M}(\mu^\mathcal{M})$ into $\Pot^\mathcal{M}(\lambda^\mathcal{M})$ for $\mathcal{M}$-cardinals determined by $F^\mathcal{M}$ (as the largest ordinal in the domain or range respectively). 

$F^\mathcal{M}$ must cohere $\mathcal{M}$, that is, $\mathcal{M} \vert (\On \cap \mathcal{M})$ is given by taking the $(\mu^\mathcal{M},\lambda^\mathcal{M})$-ultrapower of the structure $\mathcal{M} \vert \mu^{+,\mathcal{M}}$\footnote{$\mu^{+,\mathcal{M}}$ is the successor of $\mu^\mathcal{M}$ as computed in $\mathcal{M}$} and $\On \cap \mathcal{M}$ is the supremum of all ordinals coded by sets of the form $F(A)$ where $A \in \Pot^\mathcal{M}(\mu^\mathcal{M})$. Furthermore, $F = \iota^\mathcal{M} \restr \Pot^\mathcal{M}(\mu^\mathcal{M})$ where $\iota^\mathcal{M}: \mathcal{M} \vert \mu^{+,\mathcal{M}} \rightarrow \mathcal{M} \vert (\On \cap \mathcal{M})$ is the ultrapower embedding.\footnote{Of course, to be a premouse it also needs to satisfy the initial segment condition, but we will defer that discussion to the end of this section.}

We will, of course, work with suitably iterable premice throughout this work, but most of what we need can be reduced to the fine structural consequences of iterability.

\begin{lemma}\label{Soliditaet}
	Let $\mathcal{M}$ be an $n$-sound, weakly iterable\footnote{,i.e. every countable premouse embeddable into $\mathcal{M}$ is $(\omega_1,\omega_1 + 1)$-iterable} premouse. Then there exists a generalized $(n + 1)$-solidity witness for $p^\mathcal{M}_{n + 1}$ in $\mathcal{M}$.
\end{lemma}

\begin{lemma}\label{Kondensation}
	Let $\mathcal{M}$ be an $n$-sound, weakly iterable premouse. Let $\mathcal{N}$ be a premouse of the same type and $\sigma: \mathcal{N} \rightarrow \mathcal{M}$ with the following properties:
	\begin{itemize}
		\item $\sigma$ is $\Sigma^{(n)}_0$-elementary and cardinal preserving,
		\item $\rho_{n + 1}(\mathcal{N}) \leq \crit(\sigma)$,
		\item $\mathcal{N}$ is $(n + 1)$-sound above $\crit(\sigma)$.
	\end{itemize}
	Then one of the following is true:
	\begin{itemize}
		\item[$(i)$] $\mathcal{N}$ is the $\crit(\sigma)$-core of $\mathcal{M}$ and $\sigma$ is the associated core map;
		\item[$(ii)$] $\mathcal{N} = \ult_m(\mathcal{M} \vert\vert \eta, E^\mathcal{M}_\zeta)$ where $(\eta,m)$ is lexicographically least with $\rho_{m + 1}(\mathcal{M}\vert \vert \eta) < \crit(\sigma)$, $\crit(E^\mathcal{M}_\zeta)^{+,\mathcal{N}} = \crit(\sigma)$ and $E^\mathcal{M}_\zeta$ is generated by $\{\crit(E^\mathcal{M}_\zeta)\}$;
		\item[$(iii)$] $\mathcal{N} \eextend \ult(\mathcal{M}; E^\mathcal{M}_{\crit(\sigma)})$;
		\item[$(iv)$] $\mathcal{N} \eextend \mathcal{M}$.
	\end{itemize}
\end{lemma}

See \cite[9.3]{Zeman}.

\subsection{Local successors and collapsing structures}

\begin{definition}
	Let $\mathcal{N}$ be a premouse, $\delta \in \mathcal{N}$ an infinite cardinal. $\gamma \in \left(\delta,\delta^{+,\mathcal{N}}\right)$ is a \emph{local successor} (of $\delta$ in $\mathcal{N}$) if and only if $\mathcal{N} \vert \gamma \models \forall \alpha \exists f:\delta \twoheadrightarrow \alpha$, i.e. $\delta$ is the largest cardinal of $\mathcal{N} \vert \gamma$.
\end{definition} 

\begin{bemmn}\label{Nachfolger}
	Let $\mathcal{N}$ be a premouse with $\kappa \in \mathcal{N}$. If $\mathcal{N}$ has a cardinal above $\kappa$, then $\kappa^{+,\mathcal{N}} := (\kappa^+)^\mathcal{N}$ is defined in the usual way. Othwerwise, we set $\kappa^{+,\mathcal{N}} := \On \cap \mathcal{N}$.
\end{bemmn}

\begin{notat}
	Let $\mathcal{N}$ be a premouse, $\delta \in \mathcal{N}$ an infinite cardinal.
	\begin{itemize}
		\item[$(i)$] Let $\Lambda^\mathcal{N}(\delta)$ be the set of all local successors (of $\delta$ in $\mathcal{N}$).
		\item[$(ii)$] For $\gamma \in \Lambda^\mathcal{N}(\delta)$ let $\mathcal{N}_\delta$ be the least initial segment of $\mathcal{N}$ over which a surjection from $\delta$ onto $\gamma$ is definable.
		\item[$(iii)$] For $\gamma \in \Lambda^\mathcal{N}(\delta)$ let $\degree^\mathcal{N}(\gamma)$ be the least $n < \omega$ such that $\rho_{n + 1}(\mathcal{N}_\delta) = \delta$.
	\end{itemize}
\end{notat}

\subsection{Dodd parameters and projectums}

Even though we are working with $\lambda$-indexing which does not care about generators of embeddings as a matter of the basic theory, we do seem to require some of these notions for our proof. We could try to sidestep this issue by working with what we will call the Zeman parameter here, but it feels rather artificial to us.

Let $\mathcal{M}$ be an active premouse and $q \in \finsubsets{\lambda^\mathcal{M}}$; $\alpha$ is a $q$-generator of $F^\mathcal{M}$ if and only if $\iota^\mathcal{M}(f)(p \cup q) \neq \alpha$ for all $p \in \finsubsets{\alpha}$ and all $f:\finsubsets{\mu^\lambda} \rightarrow \mu^\lambda$ in $\mathcal{M}$.

$\alpha$ is a cutpoint of $F^\mathcal{M}$ if and only if $\iota^\mathcal{M}(f)(p) < \alpha$ for all $p \in \finsubsets{\alpha}$ and all $f:\finsubsets{\mu^\lambda} \rightarrow \mu^\lambda$ in $\mathcal{M}$. For our premice we only require closure under cutpoint-initial segments and not the stricter Mitchell-Steel type initial segment condition.

This necessitates sorting active premice into three types - a fact which we will ignore everywhere else in this paper. An active premouse is type $A$ if and only if $F^\mathcal{M}$ has no cutpoints, type $B$ if and only if it has a largest cutpoint, and type $C$ if and only if the set of cutpoints is cofinal in $\lambda^\mathcal{M}$.

For type $B$ premice $\mathcal{M}$, $\gamma_\mathcal{M}$ denotes the index of the largest cutpoint-initial segment of $F^\mathcal{M}$. $\gamma_\mathcal{M}$ is included as a constant in the theory of $\mathcal{M}$ meaning it must be included in all hulls we take of it. We will write $\mathcal{M}^-$ for the structure without that constant meaning hulls of $\mathcal{M}^-$ might not include $\gamma_\mathcal{M}$. (For active premice of other types $\mathcal{M}^- = \mathcal{M}$.)

$d^\mathcal{M}$, the \emph{Dodd parameter} of $\mathcal{M}$, is the unique $q \in \finsubsets{\lambda^\mathcal{M}}$ such that
\begin{itemize}
	\item $q(i)$ is the largest $q \restr i$-generator of $F^\mathcal{M}$ for all $i < \length(q)$,
	\item and there is no largest $q$-generator of $F^\mathcal{M}$.
\end{itemize}

$\tau(\mathcal{M})$, the \emph{Dodd projectum} is the supremum of all $d^\mathcal{M}$-generators of $F^\mathcal{M}$, or $\mu^{+,\mathcal{M}}$ if there are none.

\begin{bemmn}\label{Generator}
	$d^\mathcal{M}$ is a generator as a finite sequence in the sense that $\iota^\mathcal{M}(f)(a) \neq d(\mathcal{M})$ for all $a \in \finsubsets{\lambda^\mathcal{M}}$ properly below $d^\mathcal{M}$ in the lexicographical order. (To see this let $i$ be maximal with $d^\mathcal{M} \restr i = a \restr i$ and use the fact that $d^\mathcal{M} (i)$ is a $d^\mathcal{M} \restr i$-generator.)
\end{bemmn}

Our main interest in the Dodd parameter and projectum will be their relationship with the first standard parameter and first projectum, but we shall introduce an auxiliary notion first.

\begin{definition}
	Let $\mathcal{M}$ be an active premouse and let $\alpha \geq \mu^{+,\mathcal{M}}$ be an $\mathcal{M}$-cardinal. The \emph{Zeman parameter} $z^\mathcal{M}_\alpha$ of $\mathcal{M}$ relative to $\alpha$ is the least (in the lexicographical order) $z \in \finsubsets{\On \cap \mathcal{M}}$ with $\Hull^{\mathcal{M}^-}_1(\alpha \cup \{z\}) = \mathcal{M}^-$ if such a sequence exists.
\end{definition}

\begin{proposition}\label{ZemanParam}
	Let $\mathcal{M}$ be an active premouse and let $\alpha \geq \mu^{+,\mathcal{M}}$ be an $\mathcal{M}$-cardinal. Then $z^\mathcal{M}_\alpha$ exists if and only if $\alpha \geq \tau(\mathcal{M})$ and $z^\mathcal{M}_\alpha = d^\mathcal{M} \slash \alpha$.
\end{proposition}

For the proof we shall make use of the following technical lemma:

\begin{lemma}\label{technisch}
	Let $\mathcal{M}$ be an active premouse.
	\begin{itemize}
		\item[$(a)$] Let $x = \iota^\mathcal{M}(f)(q)$ for $q \in \finsubsets{\tau(\mathcal{M})}$ and $f:\finsubsets{\mu^\mathcal{M}} \rightarrow \mathcal{M} \vert \mu^{+,\mathcal{M}}$ in $\mathcal{M}$, then $x$ is $\Sigma_1$-definable over $\mathcal{M}^-$ from $q$ and parameters from $\mu^{+,\mathcal{M}}$.
		\item[$(b)$] $Hull^{\mathcal{M}^-}_1(\alpha \cup \{p\}) = \{\iota^\mathcal{M}(f)(p \cup q) \vert f:\finsubsets{\mu^\mathcal{M}} \rightarrow \mathcal{M} \vert \mu^{+,\mathcal{M}}, f \in \mathcal{M}, q \in \finsubsets{\alpha})\}$ for $\alpha \geq \mu^{+,\mathcal{M}}$.
	\end{itemize}
\end{lemma}

\begin{beweis}
	For $(a)$ take some $A \subset \mu$ in $\mathcal{M}$ coding $f$ in a recursive fashion. Then $F(A)$ is clearly $\Sigma_1$ over $\mathcal{M}^-$ from $A$ which in turn can be defined using the canonical wellorder from some ordinal below $\mu^{+,\mathcal{M}}$. The rest is straightforward.
	
	For $(b)$, the left-to-right inclusion follows by $(a)$. For the reverse, given $q \in \finsubsets{\alpha}$ let $x$ be least in the order of construction witnessing some $\Sigma_1$-statement $\phi(p \cup q)$ holding in $\mathcal{M} \vert\vert \xi$. 
	
	Without loss of generality, we may assume $\xi \in \ran(\iota^\mathcal{M})$, say $\xi = \iota^\mathcal{M}(\eta)$. Let $f:\finsubsets{\mu^\mathcal{M}} \rightarrow \mathcal{M}\vert\vert\eta$ be a function in $\mathcal{M}$ such that $f(a)$ is the least in the order of construction witness to $\mathcal{M} \vert\vert \eta \models \phi(a)$ if such a witness exists.
	
	Clearly, then $\iota^\mathcal{M}(f)(p \cup q) = x$.
\end{beweis}

\begin{beweis}[of \thref{ZemanParam}]
	By \thref{Generator} and \thref{technisch} $(b)$, $d^\mathcal{M} \notin \Hull^{\mathcal{M}^-}_1(\alpha \cup \{q\})$ for any $q < d \slash \alpha$. On the other hand, $\tau(\mathcal{M}) \cup d^\mathcal{M}$ clearly generates everything by construction. 
	
	Finally, note that if $\alpha \in \left[\mu^{+,\mathcal{M}},\tau(\mathcal{M})\right)$, then for every $q \in \finsubsets{\On \cap \mathcal{M}}$ there is some $\beta < \tau(\mathcal{M})$ such that $q \in Hull^{\mathcal{M}^-}_1(\beta \cup \{d^\mathcal{M}\})$, but this hull cannot cover everything as there are $d^\mathcal{M}$-generators above $\beta$.
\end{beweis}

Now we can investigate the relation between these parameters.

\begin{proposition}
	Let $\mathcal{M}$ be an active premouse. Then $p^\mathcal{M}_1 \leq d^\mathcal{M}$ (in the lexicographical order).
\end{proposition}

\begin{beweis}
	Assume towards a contradiction that $d^\mathcal{M} < p^\mathcal{M}_1$. By \thref{ZemanParam}, $p^\mathcal{M}_1$ would be $\Sigma_1$-definable from $d^\mathcal{M}$ and some $q \in \finsubsets{\tau(\mathcal{M})}$ which contradicts the minimality of $p^\mathcal{M}_1$.
\end{beweis}

\begin{proposition}
	Let $\mathcal{M}$ be an active premouse. Then $\rho_1(\mathcal{M}) \leq \tau(\mathcal{M})$.
\end{proposition}

\begin{beweis}
	Similarly as in the previous proof, we must have $Hull^{\mathcal{M}^-}_1(\tau(\mathcal{M}) \cup \{d^\mathcal{M}\}) = \mathcal{M}$.
\end{beweis}

For the reverse directions we do require an additional hypothesis.

\begin{lemma}\label{DoddParamEins}
	Let $\mathcal{M}$ be an active $1$-sound premouse. If $\rho_1(\mathcal{M}) \geq \mu^{+,\mathcal{M}}$, then $\rho_1(\mathcal{M}) = \tau(\mathcal{M})$.
\end{lemma}

\begin{beweis}
	Assume towards a contradiction that $\rho_1(\mathcal{M}) \in \left[\mu^{+,\mathcal{M}},\tau(\mathcal{M}) \right)$. By \thref{ZemanParam} and the fact that $\tau(\mathcal{M})$ is a limit ordinal - an $\mathcal{M}$-cardinal, in fact - we can find $\beta \in \left[\rho_1(\mathcal{M}),\tau(\mathcal{M})\right)$ such that $p^\mathcal{M}_1$ or $p^\mathcal{M}_1 \cup \{\gamma_\mathcal{M}\}$ respectively (if $\mathcal{M}$ is type $B$) is in $\mathcal{H} := \Hull^{\mathcal{M}^-}_1(\beta \cup \{d^\mathcal{M}\})$. 
	
	But then $\mathcal{H} = \Hull^\mathcal{M}_1(\beta \cup \{d^\mathcal{M}\})$, because it contains $\gamma_\mathcal{M}$ - if that exists. Furthermore, it contains $\rho_1(\mathcal{M}) \cup p^\mathcal{M}_1$ and therefore should cover everything by soundness. But, by \thref{technisch}, this contradicts the fact that there are $d^\mathcal{M}$-generators in $\left(\beta,\tau(\mathcal{M})\right)$.
\end{beweis}

\begin{lemma}\label{DoddParamZwei}
	Let $\mathcal{M}$ be an active, weakly iterable premouse and let $\alpha \geq \mu^{+,\mathcal{M}}$ be an $\mathcal{M}$-cardinal such that $\mathcal{M}$ is $1$-sound above $\alpha$. If $\mathcal{M}$ is type $A$ or type $C$, then $d^\mathcal{M} \backslash \alpha = p^\mathcal{M}_1 \backslash \alpha$. Otherwise, $d^\mathcal{M} \backslash \alpha = (p^\mathcal{M}_1 \cup e_\mathcal{M}) \backslash \alpha$ where $e_\mathcal{M} \in \finsubsets{\lambda(\mathcal{M})}$ is least such that $\gamma_M \in \Hull^{\mathcal{M}^-}_1(\tau(\mathcal{M}) \cup \{e_\mathcal{M}\})$.
\end{lemma}

\begin{beweis}
	If $\mathcal{M}$ is type $C$, then $\tau(\mathcal{M}) = \lambda^\mathcal{M}$ as it is a limit of generators, cutpoints in fact. Therefore, by \thref{DoddParamEins} there is nothing to show.
	
	If $\mathcal{M}$ is type $A$, then assume towards a contradiction that $p^\mathcal{M}_1 \backslash \alpha < d^\mathcal{M} \backslash \alpha$. By assumption, we have $d^\mathcal{M} \in \Hull^\mathcal{M}_1(\alpha \cup \{p^\mathcal{M}_1\})$. Therefore, by \thref{technisch} we can find $q < d^\mathcal{M}$ and some $f \in \mathcal{M}$ with $\iota^\mathcal{M}(f)(q) = d^\mathcal{M}$. Contradiction!
	
	For the case that $\mathcal{M}$ is type $B$, see \cite[1.1]{MartinDoddParam} noting that what they call the Dodd parameter is our Zeman parameter.
\end{beweis}

Finally, we additionally require a version of solidity for the Dodd parameter.

\begin{definition}
	Let $\mathcal{M}$ be an active premouse. For $i < \length(d^\mathcal{M})$ we let $\mathcal{M}_i$ be the Jensen potential premouse derived from $F \vert (d^\mathcal{M}(i) \cup \{d^\mathcal{M}\restr i\})$, i.e. the universe and extender sequence of the model is given by forming the $F$-ultrapower of $\mathcal{M} \vert \mu^{+,\mathcal{M}}$ using only generators from the set $d^\mathcal{M}(i) \cup d^\mathcal{M} \restr i$ (or equivalently taking the transitive collapse of
	\[ \{\iota^\mathcal{M}(f)(q \cup d(\mathcal{M}) \restr i) \vert f:\finsubsets{\mu^\mathcal{M}} \rightarrow \mathcal{M} \vert \mu^{+,\mathcal{M}}, f \in \mathcal{M}, q \in \finsubsets{d(\mathcal{M})(i)}\}) \]
	(as a substructure of $\mathcal{M} \vert (\On \cap \mathcal{M})$) and if $\iota^\mathcal{M}_i$ is the ultapower embedding, then the top extender is given by $\iota^\mathcal{M}_i \restr \Pot^\mathcal{M}(\mu^\mathcal{M})$.
	
	The \emph{Dodd solidity witness} of $\mathcal{M}$ for $d^\mathcal{M} \restr j$ is the tuple $(\mathcal{M}_i: i < j)$.
\end{definition}

\begin{lemma}\label{DoddSolide}
	Let $\mathcal{M}$ be an active, weakly iterable premouse and let $\alpha \geq \mu^{+,\mathcal{M}}$ be an $\mathcal{M}$-cardinal such that $\mathcal{M}$ is $1$-sound above $\alpha$. Then the Dodd solidity witness of $\mathcal{M}$ for $d^\mathcal{M} \backslash \alpha$ is an element of $\mathcal{M}$.
\end{lemma}

\begin{beweis}
	If $\mathcal{M}$ is type $C$, then there is nothing to show. If it is type $A$, then this is just regular solidity by \thref{technisch} and \thref{DoddParamZwei}. For type $B$ once agains see \cite[1.1]{MartinDoddParam} noting that their type of solidity witness translates over to ours by \thref{technisch}.
\end{beweis}

\section{A premouse without a unique stack}

This section will be dedicated to showing that there is not always a uniquely defined stack for a premouse. This argument was relayed to us by Ralf Schindler, but we are unsure about its exact origin.

For this section let $\mathcal{M} := (\mathcal{J}^{\vec{E}}_\alpha; \in, \vec{E})$ be a weakly iterable countable premouse with $\mathcal{M} \models \ZFC$. Let $\kappa \in \mathcal{M}$ be measurable in $\mathcal{M}$.

Let $\mu \subset \Pot^\mathcal{M}(\kappa)$ be the minimal (in the Mitchell order) non-principal normal measure on $\kappa$ in $\mathcal{M}$. Let $\mathcal{N} := \ult(\mathcal{M};\mu)$ and let $\iota_\mu: \mathcal{M} \rightarrow \mathcal{N}$ be the ultrapower embedding. Let $F_\mu := \iota_\mu \restr \Pot^\mathcal{M}(\kappa)$ and let $\lambda$ be the length of $F$, i.e. the supremum of the length of pre-wellorders coded by sets in $\{F(A) : A \in \Pot^\mathcal{M}(\kappa)\}$; note that $\mathcal{M}_0 := (J^{\vec{E}}_\lambda;\in, \vec{E} \restr \length(F_\mu), F_\mu) \eextend \mathcal{M}$ by \cite[1.2]{Farmerinternalstack}\footnote{this paper uses Mitchell-Steel indexing, but similar results should hold for $\lambda$-indexing as well}; let $\mathcal{N}_0 := \iota_\mu(\mathcal{M}_0)$.

Work in $\mathcal{N}\left[g\right]$ where $g \subset \col(\omega,\kleiner\lambda)$ is generic over $\mathcal{N}$. Pick some increasing sequence $\vec{\alpha} := (\alpha_n : n < \omega)$ cofinal in $\kappa^{+,\mathcal{M}}$ inside $\mathcal{N}\left[g\right]$. We then define relative to it a tree $T_{\vec{\alpha}}$ of finite sequences by $s \in T_{\vec{\alpha}}$ if and only if all the following conditions are met:
\begin{itemize}
	\item $s(i): \mathcal{N} \vert \kappa^{+,\mathcal{M}} \rightarrow \mathcal{N} \vert \lambda$ is a partial map for all $i < \length(s)$;
	\item $\mathcal{N} \vert \alpha_i \subset \dom(s(i))$ for all $i < \length(s)$;
	\item $\ran(s(i)) \prec \mathcal{N}^1_0$ for all $i < \length(s)$;
	\item $s(i) \restr \dom(s(j)) = s(j)$ for all $j \leq i < \length(s)$.
\end{itemize}

\begin{proposition}
	$\mathcal{N} \cap \left[T_{\vec{\alpha}}\right] \neq \emptyset$\footnote{ $\left[T\right] := \{b \in \fnktsraum{\omega}{N} \vert \forall n: b \restr n \in T\}$}.
\end{proposition}

\begin{beweis}
	$\left[T_{\vec{\alpha}}\right]$ is not empty as witnessed by $(\iota_\mu \restr \mathcal{N} \vert \beta_i : i < \omega)$ where $\alpha_i \leq \beta_i < \kappa^{+,\mathcal{M}}$ is such that $(\mathcal{M} \vert \beta_i;\in, \Th^{\mathcal{M}_0}_1(\beta_i ; \emptyset)) \prec \mathcal{M}^1_0$. (Note that these sections of the embedding are in $\mathcal{N}$ by amenability.)
	
	The existence of such a branch is equivalent to the well-foundedness of the inverted tree order. The proposition thus follows by $\Delta_1$-absoluteness. 
\end{beweis}

Let then $b \in \mathcal{N} \cap \left[T_{\vec{\alpha}}\right]$. We write $\sigma_b:\mathcal{N} \vert \kappa^{+,\mathcal{N}} \rightarrow \mathcal{N}^1_0$ for $\union_{i < \omega} b(i)$, and $T_b := \ptwimg{\sigma^{-1}_b}{\Th^{\mathcal{N}_0}_1(\lambda^{+,\mathcal{N}}; \emptyset)}$. Making use of the downwards extension of embeddings lemma we get some $\mathcal{M}^b_0$ and $\sigma^+_b:\mathcal{M}^b_0 \rightarrow \mathcal{N}_0$ that is $\Sigma^{(1)}_1$-elementary, $\rho_1(\mathcal{M}^b_0) = \kappa^{+,\mathcal{M}}$ and $\mathcal{M}^b_0$ is $1$-sound.

Let then $\mu_b$ be the non-principal ultrafilter measuring $\Pot^\mathcal{N}(\kappa)$ derived from $\mathcal{M}^b_0$'s top extender.

\begin{proposition}\label{notdefinable}
	$\mu_b \notin \mathcal{N}$.
\end{proposition}

\begin{beweis}
	$\kappa$ is not a measurable cardinal in $\mathcal{N}$.
\end{beweis}

Therefore, $\mathcal{M}^b_0 \in \prestack(\mathcal{M} \vert \kappa^{+,\mathcal{M}})$, but $\mathcal{M}^b_0$ cannot form part of a well-defined stack over $\mathcal{M} \vert \kappa^{+,\mathcal{M}}$ as that would make it definable - as the unique initial segment of the stack containing exactly the ordinals $\On \cap \mathcal{M}^b_0$ - and thus an element of $\mathcal{N}$ by homogeneity of the collapse which clearly contradicts \thref{notdefinable}.

\begin{bemmn} This finishes the main part of the argument, but please take note of the following remarks:
	\begin{itemize}
		\item[$(i)$] $\mathcal{M}^b_0$ has countable size in $\mathcal{N}\left[g\right]$. We can improve on this by working in $\mathcal{N}[g \cap \col(\omega,\kleiner\kappa)][h]$ where $h \in \mathcal{N}\left[g\right]$ is generic over $\mathcal{N}[g \cap \col(\omega,\kleiner\kappa)]$ for the Namba forcing. We can then find $\vec{\alpha}$ cofinal in $\kappa^{+,\mathcal{M}}$ and proceed as before to get $\mathcal{M}^b_0$ that is of size $\aleph_1$.
		\item[$(ii)$] In general, no better result is possible using this method, as under sufficient self-iterability $\mathcal{M}$ is going to be its own core model \cite{FarmerCoreModel} and the stack over cardinal initial segments of the core model is always defined above $\aleph_2$ by \cite{gitikshelahschindlerpcfwoodincard}.
		\item[$(iii)$] If we want examples of larger sizes, we therefore need to iterate. Say $\kappa' < \kappa$ is measurable in $\mathcal{M}$. If $\mathcal{M}_l,\mathcal{M}_r$ end-extending $\mathcal{M} \vert \kappa^{+,\mathcal{M}}$ are two incompatible mice projecting to $\kappa^{+,\mathcal{M}}$, we can then iterate by measures with critical point $\kappa'$ and their images to blow up both mice. The restriction of both maps to $\kappa^{+,\mathcal{M}}$ is the same and therefore the images are still incompatible. Furthermore, as linear iterates of iterable premice, they are still countably iterable.
	\end{itemize}
\end{bemmn}

We can, in fact, even get examples where $\mathcal{M} \cap \On$ is a singular cardinal, but this seems like it requires slightly more. Let us now assume that in $\mathcal{M}$ there are two cardinals $\kappa < \nu$ such that
\begin{itemize}
	\item $\nu$ is the limit of $(\nu_i : i < \omega)$ where $\nu_i$ is measurable for all $i < \omega$, w.l.o.g. $\nu_0 > \kappa$,
	\item $\kappa$ is $\nu$-strong, i.e. in $\mathcal{M}$ there exists an extender $E$ with critical point $\kappa$ and $H^\mathcal{M}_\nu \subset \ult(\mathcal{M};E)$.
\end{itemize}

Once again, we can find $F \in \vec{E}^\mathcal{M}$ such that $F$ has critical point $\kappa$ and is $\nu$-strong by \cite[1.2]{Farmerinternalstack}. Let it be the least one, meaning that there is no such extender in $\mathcal{N} := \ult(\mathcal{M},F)$. Let $\iota^F$ denote the ultrapower embedding. Let $\mathcal{M}_0 := \mathcal{M} \vert\vert \length(F)$ and $\mathcal{N}_0 = \iota^F(\mathcal{M}_0)$.

Let $g \subset \col(\omega,\nu)$ be generic over $\mathcal{N}$. Let $(a_i : i < \omega) \subset \vert \mathcal{N} \vert \nu \vert^{\kappa,\mathcal{N}}$ be an increasing sequence in $\mathcal{N}\left[g\right]$ with $\union_{i < \omega} a_i = \mathcal{N} \vert \nu$. Let then similar to before $T \subset \mathcal{N}$ be a tree of finite sequences $s$ with the properties:
\begin{itemize}
	\item $s(i): \mathcal{N} \vert \nu \rightarrow \mathcal{N} \vert \iota^F(\nu)$ is a partial map for all $i < \length(s)$;
	\item $a_i \subset \dom(s(i))$ for all $i < \length(s)$;
	\item $\ran(s(i)) \prec \mathcal{N}^1_0$ for all $i < \length(s)$;
	\item $s(i) \restr \dom(s(j)) = s(j)$ for all $j \leq i < \length(s)$.
\end{itemize}

Just as before, we can find branches $b \in \left[T\right]$ and form premice $\mathcal{M}^b_0 \in \prestack(\mathcal{M} \vert \nu)$. Of course, these mice are countable in $\mathcal{N}\left[g\right]$, but we can blow them up to size say $\aleph_\omega$ by hitting measures on $\nu_0$ and its images $\aleph_1$-many times, then hitting measures on $\nu_1$ and its images $\aleph_2$-many times, and so on.

\section{The proof}

\thref{maintheorem} can be reduced to two smaller results; one inspired by $\PCF$-theory and one inspired by the proof of $\square$, \cite{square}.

\begin{lemma}\label{LemmaEins}
	Let $\mathcal{M}$ be a passive premouse with $\kappa := \On \cap \mathcal{M}$. Let $\mathcal{M}_l,\mathcal{M}_r \in \prestack(\mathcal{M})$ with $\lambda:= \kappa^{+,\mathcal{M}_l} = \kappa^{+,\mathcal{M}_r}$ and $\mathcal{M}_l \vert \lambda = \mathcal{M}_r \vert \lambda$ such that 
	\[ \cof(\kappa) \neq \cof(\lambda) \]
	together with at least one of the following:
	\begin{itemize}
		\item $\mathcal{M}$ does not have a largest cardinal,
		\item $\cof(\kappa) > \omega_1$.
	\end{itemize}
	Under these assumptions, we must have $\mathcal{M}_l = \mathcal{M}_r$.
\end{lemma}

\begin{lemma}\label{LemmaZwei}
	Let $\mathcal{M}$ be a passive premouse with $\kappa := \On \cap \mathcal{M}$. Let $\mathcal{M}_l,\mathcal{M}_r \in \prestack(\mathcal{M})$ with $\lambda := \kappa^{+,\mathcal{M}_l} = \kappa^{+,\mathcal{M}_r}$ and $\mathcal{M}_l \vert \lambda = \mathcal{M}_r \vert \lambda$ such that 
	\[ \cof(\lambda) > \omega, \]
	then $\mathcal{M}_l = \mathcal{M}_r$.
\end{lemma}

\thref{maintheorem} now follows quite easily from those two lemmas:

\begin{beweis}[Proof of \thref{maintheorem}]
	Let $\mathcal{M}_l,\mathcal{M}_r$ as in the statement of the theorem. We can assume that $\lambda:= \kappa^{+,\mathcal{M}_l} = \kappa^{+,\mathcal{M}_r}$ and $\mathcal{M}_l \vert \lambda = \mathcal{M}_r \vert \lambda$ by considering a minimal disagreement between the premice if such exists.
	
	If $\cof(\lambda) > \omega$, then the desired outcome follows immediately by \thref{LemmaZwei}. Otherwise, $\cof(\lambda) = \omega$ and it is here where we use the assumption $\cof(\kappa) > \omega$. Applying \thref{LemmaEins} then finishes the proof.
\end{beweis}

\subsection{Proof of \thref{LemmaEins}}

Let $\mathcal{M}_l,\mathcal{M}_r$ be as in the statement of the lemma. By the definition of $\prestack(\mathcal{M})$, there are natural numbers $n_l,n_r$ such that $\mathcal{M}_l$ and $\mathcal{M}_r$ are $(n_l + 1)$-sound and $(n_r + 1)$-sound respectively and $\rho_{n_l + 1}(\mathcal{M}_l) = \rho_{n_r + 1}(\mathcal{M}_r) = \kappa$. To simplify our notation, we will set $p_l := p^{\mathcal{M}_l}_{n_l + 1}$ and $p_r := p^{\mathcal{M}_r}_{n_r + 1}$.

\begin{notatmn}\label{Richtung}
	In the following whenever we make definitions or statements that apply equally to both sides of our comparison mutatis mutandis, we will use the subscript ``$d$''. For example, instead of writing ``$\mathcal{M}_l$ and $\mathcal{M}_r$ are $(n_l + 1)$-sound and $(n_r + 1)$-sound respectively'', we will simply write ``$\mathcal{M}_d$ is $(n_d + 1)$-sound''.
\end{notatmn}

We now want to consider hulls $\Hull^{\mathcal{M}_d}_{n_d + 1}(\delta \cup \{p_d\})$ collapsing to premice $\mathcal{M}^\delta_d$ where $\delta < \kappa$ is an $\mathcal{M}$-cardinal.

\begin{proposition}\label{AnfangsstückEins}
	Let $\mathcal{N}$ be a premouse, and $n < \omega$ such that $\mathcal{N}$ is $(n + 1)$-sound and let $\delta < \rho_{n + 1}(\mathcal{N})$ be a cardinal in $\mathcal{N}$ such that $\Hull^{\mathcal{N}}_{n + 1}(\delta \cup \{p^\mathcal{N}_{n + 1}\})$ contains a generalized $(n + 1)$-solidity witness for $p^\mathcal{N}_{n + 1}$.
	
	Let $\sigma^*:\mathcal{N}^* \rightarrow \Hull^{\mathcal{N}}_{n + 1}(\delta \cup \{p^\mathcal{N}_{n + 1}\})$ be the uncollapse embedding. Let $p^* := (\sigma^*)^{-1}(p^\mathcal{N}_{n + 1}$. Then $\mathcal{N}^* \eextend \mathcal{N}$ and $p^* = p^{\mathcal{N}^*}_{n + 1}$.
\end{proposition}

\begin{beweis}
	As a generalized witness for $p^\mathcal{N}_{n + 1}$ is in the range of $\sigma^*$, we easily get $p^* \leq p_{n + 1}(\mathcal{N}^*)$. Furthermore, as clearly $\mathcal{N}^* = \Hull^{\mathcal{N}^*}_{n + 1}(\delta \cup \{p^*\})$, we must have that $p^{\mathcal{N}^*}_{n + 1} = p^* \concat q$ where $q \subset \delta$. Therefore, $\mathcal{N}^*$ is $(n + 1)$-sound above $\delta$ and we can apply the condensation lemma.
	
	As $\mathcal{N}$ is $(n + 1)$-sound, we can immediately discard the possibility that $\mathcal{N}^*$ is the core. To avoid case $(ii)$, we simply have to realize that $\mathcal{N}^*$ is in fact $(n + 1)$-sound. For this it is enough to show that $\rho_{n + 1}(\mathcal{N}^*) = \delta$. ``$\kleinergleich$'' is immediate. For the other direction note that $\Th^{\mathcal{N}^*}_{n + 1}(\gamma; p^*) = \Th^{\mathcal{N}}_{n + 1}(\gamma; p^\mathcal{N}_{n + 1})$ (for $\gamma < \delta$) and is in $\mathcal{N}$ by assumption. As $\delta$ is an $\mathcal{N}$-cardinal, we have \[ \Th^{\mathcal{N}^*}_{n + 1}(\gamma ;\{p^*\}) \in \mathcal{N} \vert \delta = \mathcal{N}^* \vert \delta \]
for any $\gamma < \delta$. 
	
	Finally, $\delta$ cannot be an index of an extender on the $\mathcal{N}$ sequence - as it is a cardinal - and therefore the only case remaining is the desired one.
\end{beweis}

\begin{bemon}
	If $\mathcal{N}$ is type $C$ and $n = 0$, then $\mathcal{N}^*$ might in general not be type $C$ themselves, so therefore technically we cannot apply the condensation lemma as written in \cite{Zeman}. But in this case, we can see $\mathcal{N}^*$ as a hull of a Jensen-initial segment of $\mathcal{N}$ of the same type as $\mathcal{N}^*$ and then combine the above argument with the initial segment condition.
\end{bemon}

We shall first assume that $\mathcal{M}$ does not have a largest cardinal. We then fix some cofinal $\Delta \subset \kappa$ consisting of $\mathcal{M}$ cardinals with $\otp(\Delta) = \cof(\kappa)$.

For $\delta \in \Delta$ we consider $\mathcal{M}^\delta_d$ and $p^\delta_d$: the transitive collapse of $\Hull^{\mathcal{M}_d}_{n_d + 1}(\delta \cup \{p_d\})$ and the image of the $(n_d + 1)$-st standard parameter under the collapse map respectively. Note that without loss of generality, $\Hull^{\mathcal{M}_d}_{n_d + 1}(\delta \cup \{p_d\})$ contains a generalized $(n_d + 1)$-solidity witness for $p_d$ for all $\delta \in \Delta$ - if the standard parameter is empty, we require $\kappa \in \Hull^{\mathcal{M}_d}_{n_d + 1}(\delta \cup \{p_d\})$ instead.

\begin{bemmn}\label{kappadrin}
	There is a minor technical point here, where we require $\kappa \in (\mathcal{M}_l \cap \mathcal{M}_r)$. But otherwise there is nothing to prove. Note that $\kappa$ cannot be an index in either mouse as they end-extend $\mathcal{M}$ which is passive. This also allows us to assume $\rho_{n_d}(\mathcal{M}_d) > \kappa$.
\end{bemmn}

By \thref{AnfangsstückEins} we have $\mathcal{M}^\delta_d \eextend \mathcal{M}$. We thus get immediately that either $\mathcal{M}^\delta_l \eextend \mathcal{M}^\delta_r$ or vice versa. We will soon realize that, in fact, equality must hold.

Let us then define $f_d:\Delta \rightarrow \kappa$ by $\delta \mapsto \delta^{+,\mathcal{M}^\delta_d}$ (recall \thref{Nachfolger}). Obviously, $\mathcal{M}^\delta_d$ determines $f_d(\delta)$, but the inverse is true as well.

\begin{proposition}\label{eindeutig}
	$\mathcal{M}^\delta_d$ is the least initial segment of $\mathcal{M}$ over which a surjection from $\delta$ on to $f_d(\delta)$ is definable. $n_d$ is the least $n < \omega$ with the property that such a surjection is $\Sigma^{(n)}_1$ over $\mathcal{M}^\delta_d$.
\end{proposition}

\begin{beweis}
	By \thref{AnfangsstückEins}, $\mathcal{M}^\delta_d$ is such an initial segment. By definition it contains no surjection from $\delta$ onto $f_d(\delta)$, and therefore no shorter segment qualifies. To see that $n_d$ is the least number with the required property we make use of our assumptions to see that $\rho_{n_d}(\mathcal{M}^\delta_d) > \delta$ and therefore $\groessergleich f_d(\delta)$.
\end{beweis}

We will now, in a sense, make use of a notion from $\PCF$-theory. We realize that both $f_l$ and $f_r$ are \emph{exact upper bounds} for the same sequence of functions which then implies that they are equal almost everywhere. (We will not actually introduce the definition here. The interested party can look at \cite{approachfreeandfinestructurescales} where this relationship is made explicit.)

\begin{proposition}\label{fastüberall}
	$f_l(\delta) = f_r(\delta)$ for all but boundedly many $\delta \in \Delta$.
\end{proposition}

\begin{beweis}
	Assume not. We can then assume w.l.o.g. that there exists some $\bar{\Delta} \subset \Delta$ unbounded such that $f_l(\delta) < f_r(\delta)$ for all $\delta \in \bar{\Delta}$. By \thref{eindeutig} we must in fact have $\mathcal{M}^\delta_l \in \mathcal{M}^\delta_r$. We can thus find some $A_\delta \subset \kappa$ in $\mathcal{M}_r$ that is $\Sigma^{(n_r)}_1$-definable from parameters in $\delta \cup \{p_r\}$ such that $A_\delta \cap \delta$ codes $\Th^{\mathcal{M}_l}_{n_l + 1}(\delta;p_l)$. (We cannot in general have $A \subset \delta$ as $\delta$ itself might not be in $\Hull^{\mathcal{M}_r}_{n_r + 1}(\delta \cup \{p_r\})$.)
	
	For each $\delta$ we can now find some $\xi_\delta < \rho_{n_r}(\mathcal{M}_r)$ such that $A_\delta$ is $\Sigma_1$-definable in the structure $\mathcal{N}_{\xi_\delta} := (|\mathcal{M}_r \vert \delta|; \in, \Th^{\mathcal{M}_r}_{n_r}(\xi_\delta;p^{\mathcal{M}_r}_{n_r}))$ from parameters in $\delta \cup \{p_r\}$.
	
	As $\cof(\kappa) \neq \cof(\lambda) = \cof(\rho_{n_r}(\mathcal{M}_r))$ (by \cite[1.2]{stackmice}), we can now find some $\Delta^* \subset \bar{\Delta}$ unbounded such that $\{\xi_\delta \vert \delta \in \Delta^*\}$ is bounded by some fixed $\xi < \rho_{n_r}(\mathcal{M}_r)$. Let now $A \subset \kappa$ in $\mathcal{M}_r$ code $\Th^{N_\xi}_1(\kappa; p_r)$.
	
	As $\mathcal{M}_r \vert \lambda = \mathcal{M}_l \vert \lambda$, we thus have $A \in \mathcal{M}_l$. Pick then some $\delta \in \Delta^*$ such that $A \in \Hull^{\mathcal{M}_l}_{n_l + 1}(\delta \cup \{p_l\})$. Note that then $A \cap \delta \in \mathcal{M}^\delta_l$. $A_\delta \cap \delta$ is then easily decoded from it by projecting on a suitable coordinate. But therefore $\Th^{\mathcal{M}_l}_{n_l + 1}(\delta;p_l) = \Th^{\mathcal{M}^\delta_l}_{n_l + 1}(\delta;p^\delta_l)$ is in $\mathcal{M}^\delta_l$. Contradiction!
\end{beweis}

Combining \thref{eindeutig} with \thref{fastüberall} yields $n := n_l = n_r$, but moreover:

\begin{align*}
	(\goedel{\phi},\vec{\alpha}) \in \Th^{\mathcal{M}_l}_{n + 1}(\kappa;p_l) & \Gdw  (\goedel{\phi},\vec{\alpha}) \in \Th^{\mathcal{M}^\delta_l}_{n_l + 1}(\delta;p^\delta_l) \\
	& \Gdw (\goedel{\phi},\vec{\alpha}) \in Th^{\mathcal{M}^\delta_r}_{n_r + 1}(\delta;p^\delta_r) \\
	& \Gdw (\goedel{\phi},\vec{\alpha}) \in Th^{\mathcal{M}_r}_{n + 1}(\kappa;p^\delta_r)
\end{align*}

where $\phi$ is a $\Sigma^{(n)}_1$-formula and $\delta \in \Delta$ is such that $\vec{\alpha} \subset \delta$. Note that for the second equivalence we are using that $\mathcal{M}^\delta_l = \mathcal{M}^\delta_r$ (by \thref{eindeutig} and \thref{fastüberall}) and therefore so are their standard parameters together with \thref{AnfangsstückEins}.

As both $\mathcal{M}_l$ and $\mathcal{M}_r$ are $(n + 1)$-sound by assumption, they are completely determined by their theories giving $\mathcal{M}_l = \mathcal{M}_r$ as desired.

This completes the first part of the proof. Let us now consider the possibility that $\mathcal{M}$ has a largest cardinal, call it $\delta$.

For $\gamma \in \left[\delta,\kappa\right)$ let 
\[ \gamma^*_d := \sup ( \Hull^{\mathcal{M}_d}_{n_d + 1}(\gamma \cup \{p_l\}) \cap \kappa). \]

Note that we have
\[ \Hull^{\mathcal{M}_d}_{n_d + 1}(\gamma \cup \{p_d\}) = \Hull^{\mathcal{M}_d}_{n_d + 1}(\gamma^*_d \cup \{p_d\}). \]
(``There is a surjection from $\delta$ onto $\alpha$'' is $\Sigma_1$.)

As $\rho_{n_d + 1}(\mathcal{M}_d) \geq \kappa$ this implies $\gamma^*_d < \kappa$ for all $\gamma < \kappa$. We can now find some club $\Gamma \subset \kappa$ such that for all $\gamma \in \Gamma$:
\begin{itemize}
	\item $\gamma^*_d = \gamma$;
	\item $\Th^{\mathcal{M}_d}_{n_d + 1}(\beta;p_d)$ is in $\mathcal{M} \vert \gamma$ for all $\beta < \gamma$;
	\item $\Hull^{\mathcal{M}_d}_{n_d + 1}(\gamma \cup \{p_d\})$ contains a generalized $(n_d + 1)$-solidity witness for $p_d$.
\end{itemize}
(For this part we do seem to require $\cof(\kappa) > \omega$.)

For some $\gamma \in \Gamma$ let us now define $\mathcal{M}^\gamma_d$ as the transitive collapse of $\Hull^{\mathcal{M}_d}_{n_d + 1}(\gamma \cup \{p_d\})$ and $p^\gamma_d$ as the image of $p_d$ under the collapse embedding.

\begin{proposition}\label{AnfangsstückZwei}
	$\mathcal{M}^\gamma_d \eextend \mathcal{M}_d$ and $p^\gamma_d = p_{n_d + 1}(\mathcal{M}^\gamma_d)$ for all $\gamma \in \Gamma$ if $\gamma$ does not index an extender in $\mathcal{M}$, otherwise $\mathcal{M}^\gamma_d \eextend \ult_*(\mathcal{M}_d; \vec{E}^\mathcal{M}_\gamma)$ instead.
\end{proposition}

\begin{beweis}
	Using $\Th^{\mathcal{M}_d}_{n_d + 1}(\beta ; p_d) = Th^{\mathcal{M}^\gamma_l}_{n_d + 1}(\beta ; p^\gamma_d)$ (for $\beta < \gamma$) and that we have witnesses available we can show that $\rho_{n_d + 1}(\mathcal{M}^\gamma_d) = \gamma$. The rest is then as in the proof of \thref{AnfangsstückEins} with the exception that we cannot eliminate the possibility that $\gamma$ indexes an extender in this case.
\end{beweis}

From this point on the same argument as before applies with $\Gamma$ in place of $\Delta$. A minor complication is that $\mathcal{M}^\gamma_d$ might be an initial segment of an ultrapower of $\mathcal{M}$, but when this occurs depends only on $\gamma$ and therefore we still have comparability between $\mathcal{M}^\gamma_l$ and $\mathcal{M}^\gamma_r$ for all $\gamma \in \Gamma$. We skip further detail.

\subsection{Proof of \thref{LemmaZwei}}

Consider for now some $\mathcal{N} \in \prestack(\mathcal{M})$ with $\cof(\kappa^{+,\mathcal{N}}) > \omega$ and let $n < \omega$ minimal such that $\rho_{n + 1}(\mathcal{N}) = \kappa$. We will divide such $\mathcal{N}$ into two types depending on which we will assign a club $\Delta(\mathcal{N}) \subset \kappa^{+,\mathcal{N}}$.

For this introductory bit we will allow a slightly more general type of creature - this added generality will not be used in this work, but will be useful in future ones.

\begin{definition}
	Let $\mathcal{M}$ be a \emph{passive} premouse and let $\kappa := \On \cap \mathcal{M}$. $\prestack^+(\mathcal{M})$ is the set of premice $\mathcal{N}$ with the following properties
		\begin{itemize}
			\item $\mathcal{M} \eextend \mathcal{N}$,
			\item $\mathcal{N}$ is $n$-sound above $\kappa$ for $n < \omega$ minimal with $\rho_n(\mathcal{M}) \leq \kappa$
			\item $\mathcal{N}$ is weakly iterable.
		\end{itemize}  
\end{definition}

$\mathcal{N} \in \prestack^+(\mathcal{M})$ is called \emph{square} if and only if at least one of the following holds:

\begin{itemize}
	\item $\mathcal{N}$ is passive,
	\item $\rho_1(\mathcal{N}) > \kappa$,
	\item $\mu^\mathcal{N} \geq \kappa$.
\end{itemize}

\begin{lemma}[Jensen, Schimmerling-Zeman]\label{Quadrat}
	Let $\mathcal{N}$ be square. Then there exists a club $\Delta(\mathcal{N}) \subset \Lambda^\mathcal{N}(\kappa)$ such that for every $\delta \in \Delta(\mathcal{N})$ we have that $n = \degree^\mathcal{N}(\delta)$ and there exists some $\sigma:\mathcal{N}_\delta \rightarrow \mathcal{N}$ with the following properties:
	\begin{itemize}
		\item[$(i)$] $\sigma$ is $\Sigma^{(n)}_0$-elementary,
		\item[$(ii)$] $\crit(\sigma) = \delta$,
		\item[$(iii)$] $\sigma(p^{\mathcal{N}_\delta}_{n + 1}) = p^\mathcal{N}_{n + 1} \backslash \kappa$,
		\item[$(iv)$] $\ran(\sigma)$ contains a generalized $(n + 1)$-solidity witness for $p^\mathcal{N}_{n + 1} \backslash \kappa$.
	\end{itemize}
\end{lemma}

\begin{bemmn}\label{Quadratextra}
	\begin{itemize}
		\item[$(i)$] $\sigma$ is uniquely determined by $\delta$ (and $\mathcal{N}$); we will call this unique embedding $\sigma_\delta$;
		\item[$(ii)$] whenever $\delta < \eta$ are both in $\Delta(\mathcal{N})$, then $\ran(\sigma_\delta) \subset \ran(\sigma_\eta)$; therefore there exists a unique factor embedding $\sigma_{\delta,\eta}:\mathcal{N}_\delta \rightarrow \mathcal{N}_\eta$.
		\item[$(iii)$] $\mathcal{N} = \union_{\delta \in \Delta(\mathcal{N})} \ran(\sigma_\delta)$.
	\end{itemize}
\end{bemmn}

\begin{beweis}[Proof of \thref{Quadrat}]
	This is just (part of) Jensen's proof of square, \cite{HSTRalfMartin}. The properties of squareness guarantee that we may avoid protomice when using the interpolation lemma. Obviously, our premice are a lot more complicated than the ones in Jensen's original proof, but all additional details needed may be found in the proof of \cite[Lemma 3.7]{square}.
\end{beweis}

$\mathcal{N} \in \prestack^+(\mathcal{M})$ is called \emph{hip} if it is not square, i.e.

\begin{itemize}
	\item[$(i)$] $\mathcal{N}$ is active,
	\item[$(ii)$] $\rho_1(\mathcal{N}) \leq \kappa$,
	\item[$(iii)$] and $\mu^\mathcal{N} < \kappa$.
\end{itemize}

\begin{notat}
	Let $\mathcal{N}$ be hip, and let $\gamma \in \Lambda^\mathcal{N}(\mu^\mathcal{N})$. Let $\psi_\mathcal{N}(\gamma)$ be the supremum of all ordinals coded by sets of the form 
	\[ \{\<\alpha,\beta\> \vert \{\alpha,\beta\} \cup \ran(\vec{\delta}) \subset \kappa, \<(\alpha,\beta)\concat\vec{\delta}\concat d(\mathcal{N})\> \in F^\mathcal{N}(A)\}\]
	 where $A \in \mathcal{N} \vert \gamma$ is a subset of $\mu^\mathcal{N}$.
\end{notat}

\begin{bemmn}\label{steigend}
	Note that $\psi_\mathcal{N}$ as a map from $\mu^{+,\mathcal{N}}$ into $\kappa^{+,\mathcal{N}}$ is increasing and cofinal. If $\gamma > \beta$, then in $\mathcal{M} \vert \gamma$ there is a surjection from $\mu^\mathcal{N}$ onto $\Pot(\mu^\mathcal{N}) \cap \mathcal{N} \vert \beta$, say $(A_\alpha: \alpha < \mu^\mathcal{N})$. From this we get some $A \in \mathcal{M} \vert \gamma$ such that $A \cap \nu$ codes the supremum of all ordinals coded by sets from $(A_\alpha \cap \nu: \alpha < \nu)$ for any cardinal $\nu \leq \mu^\mathcal{N}$. 
\end{bemmn}

\begin{lemma}\label{NichtQuadrat}
	Let $\mathcal{N}$ be hip. Then there exists a club $\Delta(\mathcal{N}) \subset \Lambda^\mathcal{N}(\kappa)$ such that for every $\delta \in \Delta(\mathcal{N})$ there is some $\gamma \in \Lambda^\mathcal{N}(\mu^\mathcal{N})$ with $\psi_\mathcal{N}(\gamma) = \delta$ and the following properties:
	\begin{itemize}
		\item[$(i)$] $n := \degree^\mathcal{N}(\gamma) = \degree^\mathcal{N}(\delta)$;
		\item[$(ii)$] $\length(p^{\mathcal{N}_\delta}_{n + 1}) = \length(p^{\mathcal{N}_\gamma}_{n + 1}) + \length(d^\mathcal{N} \backslash \kappa)$, write $p^{\mathcal{N}_\delta, +}_{n + 1}$ for the first (i.e. largest) $\length(p^{\mathcal{N}_\gamma}_{n + 1})$ many elements of $p^{\mathcal{N}_\delta}_{n + 1}$ and $p^{\mathcal{N}_\delta, -}_{n + 1}$ for the last (i.e. smallest) $\length(d^\mathcal{N} \backslash \kappa)$ many elements;
		\item[$(iii)$] $\mathcal{N}_\gamma \cong \Hull^{\mathcal{N}_\delta}_{n + 1}(\mu^\mathcal{N} \cup \{p^{\mathcal{N}_\delta, +}_{n + 1}\})$, write $\pi^\mathcal{N}_{\gamma,\delta}$ for the anti-collapse embedding;
		\item[$(iv)$] $\<\vec{\alpha}\concat p^{\mathcal{N}_\delta, -}_{n + 1}\> \in \pi^\mathcal{N}_{\gamma,\delta}(A) \Gdw \<\vec{\alpha}\concat d^\mathcal{N}\> \in F^\mathcal{N}(A)$ for all $\vec{\alpha} \in \tuples{\kappa}$ and $A \in \Pot^{\mathcal{N}_\gamma}(\mu^\mathcal{N})$.
	\end{itemize}
\end{lemma}

\begin{bemon}
	In many cases, $(\mu^\mathcal{N},p^{\mathcal{N}_\delta, -}_{n + 1})$ will be what \cite{square} calls a \emph{divisor} of $\mathcal{N}_\delta$, but not always! The crucial difference is that we do allow $F^\mathcal{N}$ to be superstrong.
\end{bemon}

\begin{beweis}[Proof of \thref{NichtQuadrat}]
	Note that by assumption $\mathcal{N}$ is $1$-sound above $\kappa$ and therefore $\tau(\mathcal{N}), \rho_1(\mathcal{M}) \leq \kappa$ by \thref{DoddParamEins} but furthermore $\mathcal{N}$ is Dodd-solid above $\kappa$ by \thref{DoddSolide}. Let $\gamma_0 \in \Lambda^\mathcal{N}(\mu^\mathcal{N})$ be large enough such that $\iota^\mathcal{N}(f_0)(\vec{\alpha}\cup d^\mathcal{N})$ is the Dodd-solidity witness for $d^\mathcal{N} \backslash \kappa$ for some function $f_0 \in \mathcal{N} \vert \gamma_0$.
	
	The club $\Delta(\mathcal{N})$ will then be given by $\{\psi_\mathcal{N}(\gamma) \vert \gamma \in \Lambda^\mathcal{N}(\mu^\mathcal{N}) \backslash \gamma_0\}$. Fix now $\gamma \in \Lambda^\mathcal{N}(\mu^\mathcal{N})$ with $\gamma > \gamma_0$ and let $\delta := \tau_\mathcal{N}(\gamma)$ and $n := \degree^\mathcal{N}(\gamma)$. Our plan is to take an ultrapower of $\mathcal{N}_\gamma$ and then demonstrate that it must equal $\mathcal{N}_\delta$. All the required properties will either be taken care of along the way or will follow easily at the end.
	
	 Let $\mathcal{N}^* := \ult_n(\mathcal{N}_\gamma;F \vert \kappa \cup \{d(\mathcal{N})\})$. Note that $F$ might have more generators over the restricted domain $\mathcal{N} \vert \gamma$ so we explicitly form the ultrapower only with pairs $(f,a)$ where $f:\kappa \rightarrow (\mathcal{N}_\gamma)^n$ is a function in $\mathcal{N}_\gamma$ and $a \in \finsubsets{\kappa \cup d^\mathcal{N}}$ using the usual $F$-derived equivalence relation - then applying upwards extension of embeddings lemma as usual.
	 
	 Let $\pi^*:\mathcal{N}_\gamma \rightarrow \mathcal{N}^*$ be the ultrapower embedding. Moreover, we get $\sigma^*:\mathcal{N}^* \rightarrow \iota^\mathcal{N}(\mathcal{N}_\gamma)$ by sending $[f,a]$ to $\iota^\mathcal{N}(f)(a)$. It is standard to check that $\pi^*$ is $\Sigma^{(n)}_1$-elementary and $\sigma^*$ is $\Sigma^{(n)}_0$-elementary and cardinal preserving (using the full elementarity of $\iota^\mathcal{N}$). We would like to apply the condensation lemma now, but first we need to determine the fine structural parameters of $\mathcal{N}^*$.
	 
	 $\mathcal{N}^*$ by construction is clearly generated by points from the set $\kappa \cup \{\pi^*(p^{\mathcal{N}_\gamma}_{n + 1}\} \cup \{(\sigma^*)^{-1}(d^\mathcal{N})\}$. Additionally, the structure $\mathcal{N}^*$ can be built inside $\mathcal{N}$ from $\mathcal{N}_\gamma$ and a suitable fragment of $F$. Therefore, as $\kappa$ is a cardinal in $\mathcal{N}$, we have $\rho_{n + 1}(\mathcal{N}^*) = \kappa$.
	 
	 The next step is to show that $p^{\mathcal{N}^*}_{n + 1} = \pi^*(p^{\mathcal{N}_\gamma}_{n + 1})\cup (\sigma^*)^{-1}(d^\mathcal{N})$. With the above it will suffice to find a solidity witness for it in $\mathcal{N}^*$. For the upper segment we can simply use the solidity of $p^{\mathcal{N}_\gamma}_{n + 1}$ and the $\Sigma^{(n)}_1$-elementarity of $\pi^*$.
	 
	 For the lower segment we utilize Dodd-solidity: let $i < \length(d^\mathcal{N})$, by \thref{DoddSolide} the extender generated by $F \vert (d^\mathcal{N}(i) \cup d^\mathcal{N} \restr i)$, call it $G_i$, is in $\mathcal{N}$ as well as $\ran(\sigma^*)$, in fact, the potential premouse generated by $G_i$ is in and so is $\iota^G_i$ the map generated by $G_i$ over the domain $\mathcal{N} \vert \mu^{+,\mathcal{N}}$, note that it naturally factors into $\iota^\mathcal{N}$ with $d^\mathcal{N} \restr i$ in the range of the factor embedding, let $d^*_i$ be its preimage; we can then check that $((\sigma^*)^{-1}(\iota^G_i(\mathcal{N}_\gamma))), r_i)$ is the desired witness where $r_i := (\sigma^*)^{-1}(\iota^G_i(p^{\mathcal{N}_\gamma}_{n + 1}) \cup d^*_i)$; let $\vec{\alpha} \in \tuples{(\sigma^*)^{-1}(d^\mathcal{N}(i))}$ and $\phi$ be $\Sigma^{(n)}_1$, then
	 \begin{align*}
	 	\mathcal{N}^* \models \phi(\vec{\alpha},\pi^*(p^{\mathcal{N}_\gamma}_{n + 1}) \cup (\sigma^*)^{-1}(d^\mathcal{N} \restr i)) & \Rightarrow 
	 	\iota^\mathcal{N}(\mathcal{N}_\gamma) \models \phi(\sigma^*(\vec{\alpha}),\iota^\mathcal{N}(p^{\mathcal{N}_\gamma}_{n + 1}) \cup d^\mathcal{N} \restr i) \\
	 	& \Rightarrow \iota^G_i(\mathcal{N}_\gamma) \models \phi(\sigma^*(\vec{\alpha}),\iota^G_i(p^{\mathcal{N}_\gamma}_{n + 1}) \cup d^*_i) \\
	 	& \Rightarrow (\sigma^*)^{-1}(\iota^G_i(\mathcal{N}_\gamma)) \models \phi (\vec{\alpha},r_i).
	 \end{align*}
	 
	 We have thus shown that $\mathcal{N}^*$ is sound, and now the time has come to apply the condensation lemma. $\sigma^*$ cannot be a core embedding as $\iota^\mathcal{N}(\mathcal{N}_\gamma)$ is sound. $\mathcal{N}^*$ cannot be generated by an ultrapower as it is sound. $\kappa$ cannot be the index of an extender as it is a cardinal in $\mathcal{N}$. Therefore, $\mathcal{N}^* \eextend \iota^\mathcal{N}(\mathcal{N}_\gamma) \eextend \mathcal{N}$.
	 
	 By definition of $\psi_\mathcal{N}$, we easily get $\delta = \kappa^{+,\mathcal{N}^*}$. We conclude that, in fact, $\mathcal{N}^* = \mathcal{N}_\delta$. $(i)$ and $(ii)$, we have effectively already verified. $(iii)$ and $(iv)$ can easily be deduced using the maps $\pi^*$ and $\sigma^*$ respectively.
\end{beweis}

Now that we established the two relevant types and analysed their properties, all we need to finish the proof of \thref{LemmaZwei} is to consider the (by symmetry) three possible constellations.

In the following we will let $\mathcal{M}_l$ and $\mathcal{M}_r$ be as in the statement of \thref{LemmaZwei}\footnote{ Thus both are in $\prestack(\mathcal{M})$.}. Let $n_l$ and $n_r$ be minimal such that $\rho_{n_l + 1}(\mathcal{M}_l) = \kappa = \rho_{n_r + 1}(\mathcal{M}_r)$. Write $\Delta_l := \Delta(\mathcal{M}_l)$ and $\Delta_r := \Delta(\mathcal{M}_r)$. As $\mathcal{M}_l$ and $\mathcal{M}_r$ agree below $\lambda$, we have for any $\delta \in \Delta_l \cap \Delta_r$ (of which there are club many below $\lambda$) that $(\mathcal{M}_l)_\delta = (\mathcal{M}_r)_\delta$. We will abuse notations slightly here and simply write $\mathcal{M}_\delta$ going forward.

\begin{proposition}\label{squareonsquare}
	If $\mathcal{M}_l$ and $\mathcal{M}_r$ are both square, then $\mathcal{M}_l = \mathcal{M}_r$.
\end{proposition}

\begin{beweis}
	By \thref{Quadrat} $(i)$ applied on both sides, we get $n:= n_l = n_r$ immediately. Moreover,
	\begin{align*}
		\mathcal{M}_l \models \phi(\vec{\alpha},p^{\mathcal{M}_l}_{n + 1}) & \Gdw \mathcal{M}_\delta \models \phi(\vec{\alpha},p^{\mathcal{M}_\delta}_{n + 1}) \\
		& \Gdw \mathcal{M}_r \models \phi(\vec{\alpha},p^{\mathcal{M}_r}_{n + 1})
	\end{align*}
	where $\vec{\alpha} \in \tuples{\kappa}$, $\phi$ is $\Sigma^{(n)}_1$ and $\delta \in \Delta_l \cap \Delta_r$ is suitably large (recall \thref{Quadratextra} $(iii)$). As both $\mathcal{M}_l$ and $\mathcal{M}_r$ are $(n + 1)$-sound, they must be equal.
\end{beweis}

\begin{proposition}\label{hiponsquare}
	Let $\mathcal{M}_l$ and $\mathcal{M}_r$ be as in the statement of \thref{LemmaZwei}. It is impossible for $\mathcal{M}_l$ to be hip and $\mathcal{M}_r$ to be square or vice versa.
\end{proposition}

\begin{beweis}
	Assume towards a contradiction that $\mathcal{M}_l$ is hip and $\mathcal{M}_r$ is square (the other case follows by symmetry). Let $n := n_r$ ($n_l = 0$, frankly, is irrelevant for this argument). For $\delta \in \Delta_r$ let $\sigma: \mathcal{M}_\delta \rightarrow \mathcal{M}_l$ be the $\Sigma^{(n)}_0$-elementary embedding given by \thref{Quadrat}. For $\delta < \eta$ both in $\Delta_l$, we let $\sigma_{\delta,\eta}$ be the factor embedding as in \thref{Quadratextra} $(ii)$. For $\delta \in \Delta_l$ we let $\pi:\mathcal{M}_{\psi^{-1}_{\mathcal{M}_l}(\delta)} \rightarrow \mathcal{M}_\delta$ be the $\Sigma^{(n)}_1$-elementary embedding given by \thref{NichtQuadrat}.
	
	Note that $k := \length(p^{\mathcal{M}_\delta}_{n + 1}) - \length(p^{\mathcal{M}_\gamma}_{n + 1})$ is constant for $\delta \in \Delta_l \cap \Delta_r$ and $\gamma := \psi^{-1}_{\mathcal{M}_l}(\delta)$ by \thref{Quadrat} $(iii)$ and \thref{NichtQuadrat} $(ii)$. Write $p^{\mathcal{M}_r, +}_{n + 1}$ for all but the $k$ least members of $p^{\mathcal{M}_r}_{n + 1}$.
	
	For $\delta < \eta$ both in $\Delta_l \cap \Delta_r$, $\sigma_{\delta,\eta}$ then induces embeddings from $\mathcal{M}_{\psi^{-1}_{\mathcal{M}_l}(\delta)}$ into $\mathcal{M}_{\psi^{-1}_{\mathcal{M}_l}(\eta)}$. By \thref{Quadratextra}, it is not hard to see that the direct limit along these embeddings will be the collapse of $\Hull^{\mathcal{M}_r}_{n + 1}(\mu^{\mathcal{M}_l} \cup \{p^{\mathcal{M}_r, +}_{n + 1}\})$.
	
	As $\mu^{\mathcal{M}_l} < \kappa$, we have $\Th^{\mathcal{M}_r}_{n + 1}(\mu^{\mathcal{M}_l};p^{\mathcal{M}_r, +}_{n + 1}) \in \mathcal{M}_r$. But this presents a problem, because $\ptwimg{\psi^{-1}_{\mathcal{M}_l}}{\Delta_l \cap \Delta_r}$ is unbounded by \thref{steigend} and therefore a surjection from $\mu^{\mathcal{M}_l}$ onto $\mu^{+,\mathcal{M}_l}$ can be computed from $\Th^{\mathcal{M}_r}_{n + 1}(\mu^{\mathcal{M}_l};p^{\mathcal{M}_r, +}_{n + 1}(\mathcal{M}_r))$ which contradicts the fact that $\mathcal{M}_l$ and $\mathcal{M}_r$ agree up to $\kappa$!
\end{beweis}

\begin{proposition}\label{hiponhip}
	If $\mathcal{M}_l$ and $\mathcal{M}_r$ are both hip, then $\mathcal{M}_l = \mathcal{M}_r$.
\end{proposition}

\begin{beweis}
	Let $\mu_l := \mu^{\mathcal{M}_l}$ and $\mu_r := \mu^{\mathcal{M}_r}$. Similarly, $d_l := d^{\mathcal{M}_l}$, $d_r := d^{\mathcal{M}_r}$, $F_l := F^{\mathcal{M}_l}$, and $F_r := F^{\mathcal{M}_r}$. We would first like to realize that $\mu_l = \mu_r$.
	
	Assume towards a contradiction that $\mu_l < \mu_r$. As we are assuming $\rho_1(\mathcal{M}_l) = \kappa > \mu_r$, we have $F_l \vert (\mu_r \cup \{d_l\})$ naturally coded as a subset of $\mu_r$ as an element of $\mathcal{M}$. From this and $\mathcal{M} \vert \mu^+_l$ we can compute inside $\mathcal{M}$ the derived extender, call it $G$, and that $\length(G) < \mu^+_r$.
	
	By \thref{steigend}, we can now find some $\gamma_r > \length(G)$ with $\delta:= \psi_{\mathcal{M}_r}(\gamma_r) \in \Delta_l \cap \Delta_r$. Let $\gamma_l := \psi^{-1}_{\mathcal{M}_l}(\delta)$. Write $n:= \degree^{\mathcal{M}}(\gamma_l)$. 
	
	As in the proof of \thref{NichtQuadrat}, we can then form the ultapower of $\mathcal{M}_{\gamma_l}$ by $G$ (actually the restriction of $G$ to its generators as an extender over the whole of $\mathcal{M} \vert \mu^+_l$). This structure, call it $\mathcal{N}$ can then be embedded into $\iota^G(\mathcal{M}_{\gamma_l})$. Therefore, $\On \cap \mathcal{N} < \length(G)$.
	
	On the other hand, $G$ clearly factors into $F_l$, and therefore $\mathcal{N}$ factors into the ultrapower of $\mathcal{M}_{\gamma_l}$ by $F_l$ which by the proof of \thref{NichtQuadrat} is simply $\mathcal{M}_\delta$. As the maps are $\Sigma^{(n)}_1$-elementary, we have that $\mathcal{N} \cong \hull^{\mathcal{M}_\delta}_{n + 1}(\mu_r \cup \{p^{\mathcal{M}_\delta}_{n + 1}\})$. (Note we use the full standard parameter here, not just the top segment.) 
	
	Thus, $\mathcal{M}_{\gamma_r} \cong \Hull^{\mathcal{M}_\delta}_{n + 1}(\mu_r \cup \{p^{\mathcal{M}_\delta, +}_{n + 1}\})$ can be embedded into $\mathcal{N}$ which implies $\On \cap \mathcal{N} \geq \On \cap \mathcal{M}_{\gamma_r} \geq \gamma_r > \length(G)$. Contradiction!
	
	We can thus assume $\mu := \mu_l = \mu_r$. As $\psi_{\mathcal{M}_l}$ and $\psi_{\mathcal{M}_r}$ are both continuous cofinal maps, we can find some club $\Gamma \subset \Lambda^{\mathcal{M}}(\mu)$ such that $\psi(\gamma) := \psi_{\mathcal{M}_l}(\gamma) = \psi_{\mathcal{M}_r}(\gamma)$. The existence of some $\delta$ in
	\[ \Delta := \ptwimg{\psi}{\Gamma} \cap \Delta_l \cap \Delta_R \]
	implies then by \thref{NichtQuadrat} $(ii)$ that $\length(d_l) = \length(d_r)$, and thus the split of $p^{\mathcal{M}_\delta}_{\degree^\mathcal{M}(\delta) + 1}$ into $p^{\mathcal{M}_\delta, +}_{\degree^\mathcal{M}(\delta) + 1}$ and $p^{\mathcal{M}_\delta, -}_{\degree^\mathcal{M}(\delta) + 1}$ depends only on $\delta$.
	
	Moreover, for any such $\delta$ the embedding from $\mathcal{M}_{\psi^{-1}(\delta)}$ into $\mathcal{M}_\delta$ given by \thref{NichtQuadrat} $(iii)$ is clearly only dependent on $\delta$, call it $\pi_\delta$. We thus get
	\[	\<\vec{\alpha}\concat d_l\> \in F_l(A) \Gdw \<\vec{\alpha}\concat p^{\mathcal{M}_\delta, -}_{\degree^\mathcal{M}(\delta) + 1}\> 
		\in \pi_\delta(A) \Gdw \<\vec{\alpha}\concat d_r\> \in F_r(A) \]
	for all $\vec{\alpha} \in \tuples{\kappa}$ and $A \in \Pot^\mathcal{M}(\mu)$ ($\delta \in \Delta$ is simply chosen to be large enough such that $A \in \mathcal{M} \vert \psi^{-1}(\delta)$).
	
	This induces an isomorphism between $\mathcal{M}_l \vert \length(F_l)$ and $\mathcal{M}_r \vert \length(F_r)$ via 
	\[ \iota^{\mathcal{M}_l}(f)(\vec{\alpha}\concat d_l) \mapsto \iota^{\mathcal{M}_r}(f)(\vec{\alpha}\concat d_r) \]
	which, as $\mathcal{M}_l$ and $\mathcal{M}_r$ have transitive universes, must in fact be the identity. This immediately implies $\nu := F_l(\mu) = F_r(\mu)$ as both must be the largest cardinal in their shared universe.
	
	Finally then, if $A \in \Pot^\mathcal{M}(\mu)$ and $\beta < \nu$ is given by $\iota^{\mathcal{M}_l}(f)(\vec{\alpha}\concat d_l) = \iota^{\mathcal{M}_r}(f)(\vec{\alpha}\concat d_l)$, then
	\begin{align*}
		\beta \in F_l(A) & \Gdw \<\vec{\alpha} \concat d_l\> \in F_l(\{ \<\vec{\eta}\> \vert f(\eta) \in A \}) \\
					     & \Gdw \<\vec{\alpha} \concat d_r\> \in F_r(\{ \<\vec{\eta}\> \vert f(\eta) \in A \}) \\
					     & \Gdw \beta \in F_r(A).
	\end{align*}
	So, $F_l = F_r$ and we are done.
\end{beweis}

\begin{beweis}[Proof of \thref{LemmaZwei}]
	\thref{squareonsquare}, \thref{hiponsquare}, and \thref{hiponhip} clearly cover all the cases.
\end{beweis}

\bibliographystyle{alpha}
\bibliography{bibliographie}

\end{document}